\documentclass[a4paper]{amsart}
\usepackage{amsmath,amssymb,amsthm,mathtools}
\usepackage[numbers,sort&compress]{natbib}
\usepackage[expansion=false]{microtype}
\usepackage[left=3.18cm,right=3.18cm,top=2.54cm,bottom=2.54cm]{geometry}
\usepackage[unicode,colorlinks,linkcolor=blue,citecolor=blue,urlcolor=blue]{hyperref}
\usepackage{bookmark}
\usepackage{tikz}
\newtheorem{theorem}{Theorem}[section]
\numberwithin{equation}{section}
\newtheorem{lemma}{Lemma}[section]
\newtheorem{proposition}[lemma]{Proposition}
\newtheorem{corollary}{Corollary}[section]
\newcommand{\step}[2]{\par\smallskip\noindent\textit{Step #1. #2.}\enspace}
\begin{document}
\title[Magnetic flux branching and scaling laws]
{Magnetic Flux Branching in Type-I Superconductors: Sharp Scaling Laws in a Half-Space Model}
\begin{abstract}
We give a quantitative form of Landau's prediction of magnetic flux
branching in the half-space model of Cosenza, Goldman and Otto for
type-I superconductors. Every minimizer has a single branch deep
in the sample. At almost every small depth \(t\), each branch carries
a flux of order \(t^{8/7}\), and the internal energy in a layer of
thickness \(t\) is of order \(t^{3/7}\). On the surface, every disk
of radius \(r\leq1\) centered on the support of the flux measure
carries a flux comparable to \(r^{8/5}\). This proves the half-space
version of the dimension conjecture of Conti, Otto and Serfaty.
We show how to test the \(8/5\) law in a single magnetic image
by measuring flux correlations at separations larger than the probe height.
\end{abstract}
\author{Yu Lei}
\author{Jianbo Yang}
\address{School of Mathematics and Center for Nonlinear Studies, Northwest University, Xi'an 710127, PR China}
\email{leiyu@stumail.nwu.edu.cn}
\address{School of Mathematics and Center for Nonlinear Studies, Northwest University, Xi'an 710127, PR China}
\email{yjb489@stumail.nwu.edu.cn}
\maketitle

\section{Introduction}

In the intermediate state of a type-I superconductor, normal and
superconducting regions coexist. Magnetic flux passes through the
normal regions. In 1938 Landau \cite{Landau38} proposed that the
normal layers, thick in the interior, divide into finer layers near
the surface. Branching increases the area of the interface between
the two phases but allows the field to spread out as it leaves the
sample. The resulting decrease in the exterior magnetic energy can
more than offset the cost of the additional interface.

Early experiments showed branching in some samples and little
evidence of it in others \cite{AL,Lerski}. One difficulty in reading
a magnetic image, as the experiments on lead and \(\mathrm{PdTe}_2\)
illustrate \cite{Pro05,Garcia}, is that a single tube can widen
near the surface without dividing or losing any of its flux.

We study the flux carried by an individual branch at depth \(t\)
and the diameter of the set where this flux reaches the surface.
In the half-space model of Cosenza, Goldman and Otto \cite{CGO},
these quantities have orders \(t^{8/7}\) and \(t^{5/7}\), respectively,
at almost every small depth. The two exponents are related by the
distribution of flux on the surface. A disk of radius \(r=t^{5/7}\)
centered on the support of the surface measure carries a flux of
order \(r^{8/5}=t^{8/7}\), comparable to that of one branch at
depth \(t\).

\subsection{The model}

Choksi, Kohn and Otto \cite{CKO} and Choksi, Conti, Kohn and Otto
\cite{CCKO} studied the scaling of the minimum energy in a sharp
interface model. For the Ginzburg--Landau functional, the bounds
of Conti, Otto and Serfaty \cite{COS} distinguish two regimes at
small applied fields. In one the flux becomes nearly uniform at
the surface. In the other it remains nonuniform.

In the first regime, Conti, Goldman, Otto and Serfaty \cite{CGOS}
derived a transport problem with prescribed boundary data.
Goldman \cite{Gold} studied a self-similar minimizer in two dimensions.
Here we are interested in the case where the boundary distribution
is free to vary. For the derivation of reduced models in this setting
see Cosenza \cite{Cosenza} and, in two dimensions, Cosenza, Goldman
and Zilio \cite{CGZ}. Related local estimates arise in the study of
phase transitions \cite{KM,Conti,CDKZ,CDZ} and micromagnetism
\cite{CKOm,RR}.

The half-space model of \cite{CGO} describes a rescaled portion of
the sample near one face. Each tube is represented by a curve and
the flux it carries. Although the shape of a cross section is lost,
its perimeter enters the model through the interfacial energy.
Indeed, a circular tube of radius \(a\) with constant axial induction
\(B>0\) carries flux \(\varphi=\pi a^2 B\). Its lateral area per unit
length is \(2\pi a=2\sqrt{\pi/B}\sqrt{\varphi}\), which accounts
for the square root in the energy below.

Write \(x\in\mathbb R^2\) for the horizontal variable and \(t>0\)
for depth. We normalize the total flux to one. At almost every depth
the flux distribution has the form
\[
  \mu_t=\sum_i\varphi_i(t)\delta_{X_i(t)},\qquad
  \varphi_i(t)>0,\qquad \sum_i\varphi_i(t)=1,
\]
where the \(X_i(t)\) are distinct. We denote by \(N(t)\) the number
of these points and by \(\mu_0\) the trace on the surface. The
continuity equation expresses conservation of flux. We recall the
admissible class \(\mathcal A^*\) and the precise definition of the
internal energy \(I\) in Section~2.

In terms of the branches, the energy reads
\[
\begin{aligned}
 \mathcal E(\mu)
 &=\int_0^\infty\!
   \left(\sum_i\sqrt{\varphi_i(t)}-1\right)\,dt
   +\int_0^\infty\!\sum_i\varphi_i(t)|\dot X_i(t)|^2\,dt\\
 &\quad+\iint_{\mathbb R^2\times\mathbb R^2}
        \frac{d\mu_0(x)\,d\mu_0(y)}{|x-y|}.
\end{aligned}
\]
The first term measures the excess interfacial energy over that
of a single branch. The second is the cost of moving flux in the
horizontal direction. Their sum is \(I(\mu)\). The last term is
the magnetic energy outside the sample, with the normalization of
\cite{CGO}. We fix the barycenter to remove translations and consider
\begin{equation}\label{eq:halfspace}
 e=\inf\left\{\mathcal E(\mu)\ \bigg|\ 
 \mu\in\mathcal A^*,\quad \mu_0(\mathbb R^2)=1,\quad
 \int_{\mathbb R^2}x\,d\mu_0(x)=0\right\}.
\end{equation}

The exponents can be read off from a change of scale. Multiply all
fluxes by \(m\), horizontal distances by \(r\), and depths by \(h\).
For total flux \(m\) the single-branch term subtracted in the first
integral is \(\sqrt m\). The three terms in the energy are then
multiplied, respectively, by
\[
             m^{1/2}h,\qquad \frac{mr^2}{h},\qquad \frac{m^2}{r}.
\]
These factors agree when
\[
              m=r^{8/5},\qquad h=r^{7/5}.
\]
In terms of depth, the corresponding horizontal scale is \(h^{5/7}\),
the flux is \(h^{8/7}\), and the common energy factor is \(h^{11/7}\).

The change of scale applies to the entire configuration. Moving
only the flux in one disk also changes its interaction with the
flux outside the disk. The question is whether the exponent \(8/5\)
still governs the mass of each disk centered on the support.

\subsection{Main results}

We write \(a\lesssim b\) if \(a\leq Cb\) for an absolute constant
\(C\), and \(a\sim b\) if both inequalities hold.

\begin{theorem}\label{thm:surface}
Let \(\mu\) be a minimizer of \eqref{eq:halfspace}. Then
\[
       \mu_0(B_r(x))\sim r^{8/5}
       \qquad (x\in\operatorname{supp}\mu_0,\quad 0<r\leq1).
\]
In particular,
\[
       \dim_H\mu_0=\dim_H(\operatorname{supp}\mu_0)=\frac85.
\]
\end{theorem}

To associate a portion of the surface with each branch, we follow
the paths from the surface into the sample, as in Section~2. For
an atom \(y\) at depth \(t\), let \(\nu_{t,y}\) be the distribution
of the starting points of the paths reaching \(y\), with their
original weights. Then \(\nu_{t,y}\leq\mu_0\) and
\(\nu_{t,y}(\mathbb R^2)=\mu_t(\{y\})\).
Write \(S_{t,y}=\operatorname{supp}\nu_{t,y}\).

\begin{theorem}\label{thm:branching}
Let \(\mu\) be as in Theorem~\ref{thm:surface}. For almost every
\(0<t\le1\) and every atom \(y=X_i(t)\),
\[
 \varphi_i(t)\sim t^{8/7},\qquad N(t)\sim t^{-8/7},\qquad
 \operatorname{diam} S_{t,y}\sim t^{5/7}.
\]
Almost every path satisfies \(|X(t)-X(0)|\le Ct^{5/7}\) for all
\(t>0\). There is an absolute \(T_0\) such that
\(\mu_t=\delta_0\) for every \(t\ge T_0\).
\end{theorem}

Theorem~\ref{thm:branching} makes Landau's picture of successive
branching precise in the half-space model. Deep in the sample a
single branch carries all the flux. Towards the surface the number
of branches grows like \(t^{-8/7}\) and the flux per branch falls
like \(t^{8/7}\) at almost every small depth. The model leaves open
how many branches form at each division. The diameter above measures
the spread of the descendants on the surface. The width of a tube
at depth \(t\) does not enter the model.

The internal and exterior energies can now be compared at the scales
suggested by the model. At height \(z>0\) above the surface, write
\(b_z\) for the Poisson extension of \(\mu_0\) defined in
Section~\ref{exterior}.

\begin{theorem}\label{thm:energy}
For every minimizer of \eqref{eq:halfspace} and all sufficiently
small \(t,r>0\),
\[
 I(\mu,(0,t))\sim t^{3/7},\qquad
 \int_0^r\int_{\mathbb R^2}b_z(x)^2\,dx\,dz\sim r^{3/5}.
\]
In particular, the two quantities are comparable when \(t=r^{7/5}\).
\end{theorem}

The upper bound in Theorem~\ref{thm:surface} controls the boundary
potential in the variations of Section~4. The resulting path estimates
give both the lower bound and the branching law in Section~5.
Only the surface law is needed for the exterior field.

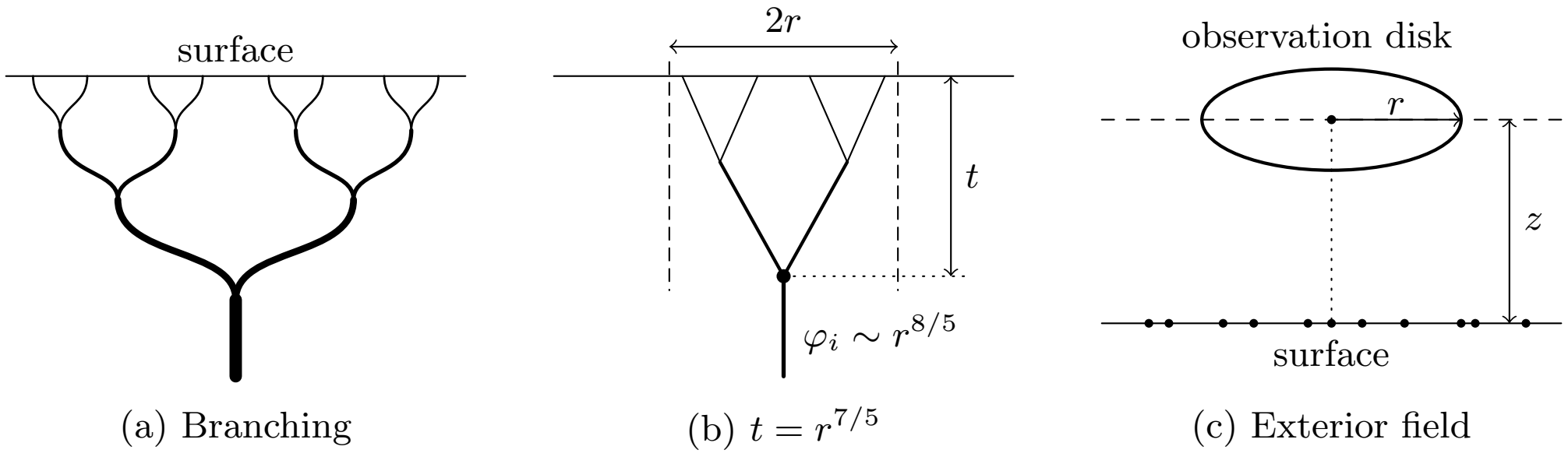
\begin{figure}[htbp]
\centering
\begin{tikzpicture}[x=1cm,y=1cm,font=\small,line cap=round,line join=round]
\begin{scope}
\draw (-1.95,0)--(1.95,0);
\node[above] at (0,0) {surface};
\draw[line width=3pt] (0,-2.55)--(0,-1.9);
\foreach \a in {-1,1}{
 \draw[line width=1.65pt] (0,-1.9)..controls (0,-1.45) and (\a,-1.55)..(\a,-1.05);
 \foreach \b in {-1,1}{
  \draw[line width=1pt] (\a,-1.05)..controls (\a,-.79) and (\a+.49*\b,-.85)..(\a+.49*\b,-.46);
  \foreach \c in {-1,1}{
   \draw[line width=.52pt] (\a+.49*\b,-.46)..controls (\a+.49*\b,-.24) and (\a+.49*\b+.23*\c,-.25)..(\a+.49*\b+.23*\c,0);
  }
 }
}
\node at (0,-2.99) {(a) Branching};
\end{scope}
\begin{scope}[xshift=4.65cm]
\draw (-1.95,0)--(1.95,0);
\draw[<->] (-.97,.25)--(.97,.25) node[midway,above] {\(2r\)};
\draw[densely dashed] (-.97,.12)--(-.97,-1.82) (.97,.12)--(.97,-1.82);
\draw[line width=1pt] (0,-2.55)--(0,-1.70);
\foreach \a in {-1,1}{
 \draw[thick] (0,-1.70)--(.54*\a,-.73);
 \foreach \b in {-1,1}{\draw (.54*\a,-.73)--(.54*\a+.32*\b,0);}
}
\fill (0,-1.7) circle(1.7pt);
\draw[dotted] (0,-1.70)--(1.55,-1.70);
\draw[<->] (1.42,0)--(1.42,-1.70) node[midway,right] {\(t\)};
\node[anchor=west] at (.04,-2.18) {\(\varphi_i\sim r^{8/5}\)};
\node at (0,-2.99) {(b) \(t=r^{7/5}\)};
\end{scope}
\begin{scope}[xshift=9.3cm]
\draw (-1.95,-2.1)--(1.95,-2.1);
\foreach \a in {-1.55,-1.38,-.92,-.66,-.2,0,.26,.62,1.1,1.22,1.65}
 {\fill (\a,-2.1) circle(1.05pt);}
\draw[dashed] (-1.95,-.37)--(1.95,-.37);
\draw[thick] (0,-.37) ellipse (1.1 and .43);
\fill (0,-.37) circle(1.1pt);
\draw[->] (0,-.37)--(1.1,-.37) node[midway,above,inner sep=1pt] {\(r\)};
\draw[dotted] (0,-.37)--(0,-2.1);
\draw[<->] (1.51,-2.1)--(1.51,-.37) node[midway,right] {\(z\)};
\node[above] at (-.12,.12) {observation disk};
\node[below] at (0,-2.12) {surface};
\node at (0,-2.99) {(c) Exterior field};
\end{scope}
\end{tikzpicture}
\caption{The branching pattern in (a) is schematic. No binary splitting
rule is assumed. The depth \(t\) is measured into the sample and
the height \(z\) into the exterior.}\label{fig:scales}
\end{figure}

\smallskip
\noindent\textit{The dimension conjecture.}
For a plate of thickness \(2T\) with periodic horizontal section
\(Q=(\mathbb R/\mathbb Z)^2\), the two surface terms are
\[
  \lambda\|\mu_{-T}-1\|_{H^{-1/2}(Q)}^2
  +\lambda\|\mu_T-1\|_{H^{-1/2}(Q)}^2.
\]
Conti, Otto and Serfaty conjectured that both traces of a minimizer
have Hausdorff dimension \(8/5\) for every \(\lambda,T>0\).
De Philippis, Goldman and Ruffini \cite{DGR} showed that for symmetric
minimizers it suffices to bound the energy in a layer of thickness
\(\varepsilon\) by \(C\varepsilon^{3/7}\), the same power as in
Theorem~\ref{thm:energy}. With one horizontal variable the exponent
changes. In that setting Cosenza, Goldman and Koser \cite{CGK}
obtained a dimension formula under an Ahlfors regularity assumption.

Cosenza, Goldman and Otto \cite{CGO} introduced the half-space
problem \eqref{eq:halfspace} and proved the existence of a compactly
supported minimizer. For such a minimizer they showed that a local
upper bound of order \(r^\alpha\), with \(\alpha>1\), forces
\(\alpha\leq8/5\) under the hypotheses of their Theorem~1.4.
Theorem~\ref{thm:surface} gives both bounds at the endpoint directly
from minimality. It proves the half-space version of the conjecture.
Our argument uses the kernel \(1/|x-y|\) on the plane and leaves the
periodic plate problem open.

\subsection{Comparison with experiments}\label{comparison}

Figure~\ref{fig:scales} distinguishes three lengths. In a single
image one can vary the radius \(r\) of the disk over which the field
is integrated. Repeating the scan at different heights varies the
distance \(z\) of the probe from the surface. Neither procedure
selects a section at depth \(t\) inside the sample.

\smallskip
\noindent\textit{Experimental observations.}
Lerski \cite[Chapter~1]{Lerski} describes the branching observed by
Solomon and by Allen and Lerski \cite{AL}. In his own experiments
he found little branching for the sample geometry he used.
In a scanning SQUID study of \(\mathrm{PdTe}_2\), Garcia-Campos,
Huang, de Visser and Hasselbach \cite{Garcia} observed a single
funnel-like branching per normal domain at low and intermediate
fields. They estimated the widening of a tube from the change in
field strength near the surface.

Let \(S_{\rm bulk}\) and \(S_{\rm surf}\) denote the areas of two
sections of the tube. Taking the field in the bulk to be the critical
field \(H_c\), conservation of flux gives the approximation
\[
 H_c S_{\rm bulk}\simeq H_{\rm surf}S_{\rm surf}.
\]
Near the onset of the intermediate state the authors used the peak
field measured above the sample as an estimate of \(H_{\rm surf}\).
They found \(H_{\rm surf}/H_c\simeq 1/2\) \cite[Fig.~4]{Garcia}.
For circular sections this amounts to an increase in diameter by
a factor of about \(\sqrt{2}\). The same total flux can pass through
both sections even though the peak field decreases.

Theorem~\ref{thm:branching} concerns the division of that total flux.
For example, follow a branch of flux \(\varphi_i(t)\) towards the
surface and let \(D_i(s,t)\) count its descendants at depth \(s<t\).
By Lemma~\ref{loop}, each atom at \(s\) sends all its mass to one
atom at \(t\). Hence, for almost every pair \(0<s<t\leq1\),
\[
 t^{8/7}\sim\varphi_i(t)
 =\sum_{j:\,j\ {\rm reaches}\ i}\varphi_j(s)
 \sim D_i(s,t)\,s^{8/7},
 \qquad D_i(s,t)\sim(t/s)^{8/7}.
\]
The estimate counts descendants between two sections, however
many divisions occur in between. Testing it would require matching
branches across those sections. The diameter in
Theorem~\ref{thm:branching} likewise concerns the whole set of surface
points reached by the descendants. The diameter ratio inferred for
one tube cannot determine either exponent.

Field history matters when comparing these observations with
minimizers. At the same applied field in lead, Prozorov and
collaborators \cite{Pro05} observed tubes on flux entry and lamellae
on exit, with a weaker field above the tubes. In hemispheres and
cones without a geometric barrier, tubes predominated in both
directions at intermediate fields \cite{Pro07}. The pattern also
depended on the rate of change of the field \cite{Pro09}.
Comparing images on entry and exit at several rates can reveal
this dependence. Even a reproducible pattern may be metastable.

Gao and collaborators \cite[Fig.~3]{Gao} moved and merged tubes in
tantalum with a magnetic tip. In Lemma~\ref{loop}, merging describes
how branches meet as one follows them into a fixed sample. The lemma
gives no information about the motion of tubes under an applied force.

\smallskip
\noindent\textit{Comparison with the model.}
A quantitative comparison of surface fluxes must take the probe
height into account.
The magneto-optical measurements on lead in \cite{Pro05} were made
about \(10\,\mu\mathrm{m}\) above the sample. The SQUID measurements
in \cite[Fig.~4]{Garcia} were made about \(350\,\mathrm{nm}\) above
\(\mathrm{PdTe}_2\). In the latter experiment the authors recorded
the peak field in each image as they varied the applied field.
Theorem~\ref{thm:surface} suggests fixing the applied field and
integrating the normal induction over disks of different radii
in one image.

Write \(F_z(x,r)\) for the integral over the disk of radius \(r\)
in the observation plane above \(x\). For an ideal probe above a
flat sample, Corollary~\ref{probe} gives
\[
 F_z(x,r)\sim
 \begin{cases}
 r^2 z^{-2/5},&0<r\le z,\\
 r^{8/5},&z\le r\le1,
 \end{cases}
 \qquad x\in\operatorname{supp}\mu_0,\quad 0<z\le1.
\]
Thus at fixed positive height one eventually recovers an area law
as the disk shrinks, even for a surface measure of dimension \(8/5\).
The two heights quoted above refer to different materials and field
protocols. They cannot be used as a pair of measurements on the same
configuration. On a given specimen one would look for radii larger
than both the probe height and the lateral resolution, yet small
compared with the distance to the edge. In this range the ratio
\(F_z(x,r)/r^{8/5}\) should stay between two positive bounds at
all such centers. It need not be constant, and the slope over a
finite range of radii need not equal the exponent exactly.

Choosing the centers poses a difficulty. At positive height the
field is smooth, and a positive signal need not come from a point
directly above the support. One can avoid choosing centers by
using pairs of pixels. Let \(p_i\) be the fraction of the total
flux recorded in the pixel centered at \(x_i\). For each radius
\(r\) consider
\[
                  \sum_{|x_i-x_j|<r} p_i p_j .
\]
This is the probability that two pixels chosen independently in
proportion to their flux lie less than \(r\) apart.
By Corollary~\ref{corr} the corresponding continuum integral has
the same two powers of \(r\) as the disk flux. A single image at
fixed height and applied field therefore suffices for this comparison,
without tracing individual tube boundaries. The pixel spacing must
be small compared with \(r\), since the diagonal contribution
\(\sum_i p_i^2\) can otherwise dominate the sum.

Images of the same state at several heights allow a second comparison.
The integral of the squared normal field varies with height as
\(z^{-2/5}\) up to constant factors (Corollary~\ref{energies}).
For pixels of area \(\Delta A\), the corresponding sum is
\(\Delta A\sum_i b_{z,i}^2\), where \(b_{z,i}\) is the calibrated
normal field. The images must share a common flux normalization.
One must also subtract the applied background and account for the
probe response and the flux outside the field of view.

The experiments cited here give evidence of spreading and, in some
samples, of branching. They do not establish the exponents \(8/5\)
for disk flux, \(8/7\) for branch flux or \(-2/5\) for the integral
of the squared normal field. Even a measurement of the exterior
field at several heights would leave the internal transport cost
undetermined. A direct test of the \(3/7\) law for the internal
energy would require tracking the positions and fluxes of branches
in successive sections of the sample.

\subsection{Outline of the proof}

The upper bound rests on a comparison in a disk of radius \(r\)
carrying flux \(\Phi\). Spreading the starting points can save
boundary energy of order \(\Phi^2/r\). How much of this saving
remains depends on where the paths go. We group them by their
positions at depth \(T\sim r^3/\Phi\). For nearby destinations
we spread the starting points symmetrically about their old positions
so that the barycenter of each group stays fixed. For distant
destinations we bring the starting points closer to the endpoints.
The saving in transport cost then pays for the change in boundary
energy. Lemma~\ref{compare} combines the two estimates.

For the lower bound we follow the paths that reach a common atom.
Contracting this family controls its average cost. To pass from an
average to an estimate along a single path, we vary the relative
weights within the family. The marginal cost, including the boundary
potential, is then the same for almost every path in the family.
Proposition~\ref{single} bounds the distance traveled and controls
the reciprocal square root of the mass along a path. Summing the
latter estimate over dyadic depths yields, for almost every small
\(t\),
\[
 |X(t)-X(0)|\lesssim t^{5/7},\qquad \varphi_i(t)\gtrsim t^{8/7}.
\]

Given \(x\in\operatorname{supp}\mu_0\), take \(t\) to be a small
constant times \(r^{7/5}\) at a depth where both estimates hold.
Paths starting in \(B_{r/4}(x)\) have positive total mass and
almost all of them reach \(B_{r/2}(x)\). Choose an atom there.
All the flux reaching this atom comes from \(B_r(x)\).
Its mass is at least a constant times \(t^{8/7}\sim r^{8/5}\).

\section{Preliminaries}
\subsection{Admissible configurations and energy}
We follow \cite[Section 2]{CGO}. We write $B_r=B(0,r)$. A pair $(\mu,m)\in\mathcal A$ satisfies
\[
 \partial_t\mu+\operatorname{div}m=0,\qquad m\ll\mu,\qquad
 \mu=\mu_t\otimes dt\quad\text{in }\mathbb R^2\times(0,\infty).
\]
The measures $\mu_t$ are nonnegative with finite second moments. Their mass $\Phi$ is independent of $t$. For almost every $t>0$,
\[
 \mu_t=\sum_i\varphi_i(t)\delta_{X_i(t)},\qquad
 \varphi_i(t)>0,\qquad\sum_i\varphi_i(t)=\Phi,
\]
where the points $X_i(t)$ are distinct. We write $\mu\in\mathcal A^*$ if such a flux $m$ exists.

On an interval $(a,b)$ the internal energy of the pair is
\[
 I(\mu,m,(a,b))=\int_a^b\left(\sum_i\varphi_i(t)^{1/2}-\Phi^{1/2}\right)dt
 +\int_{\mathbb R^2\times(a,b)}\left|\frac{dm}{d\mu}\right|^2d\mu.
\]
The subtraction makes the first term vanish on a single branch. Minimizing over $m$ gives
\[
 I(\mu,(a,b))=P(\mu,(a,b))+E(\mu,(a,b)),
\]
where $P$ is the first term and $E(\mu,(a,b))$ is the minimum action. We use $I(\mu)$ for the internal energy on $(0,\infty)$ and $\mathcal E(\mu)$ for the full energy in \eqref{eq:halfspace}.

By the Benamou--Brenier formula \cite{BB,San}, see also \cite[(2.6)]{CGO},
\begin{equation}\label{w2}
 W_2^2(\mu_a,\mu_b)\le (b-a)E(\mu,(a,b)).
\end{equation}
Finite energy thus gives a $W_2$-continuous representative up to $t=0$.

\subsection{The potential}
With the normalization of \cite[(2.2)]{CGO}, the potential of a finite positive measure $\sigma$ and its energy are given by
\[
 u(x)=\int_{\mathbb R^2}\frac{d\sigma(y)}{|x-y|},\qquad
 \|\sigma\|_{H^{-1/2}(\mathbb R^2)}^2=\int_{\mathbb R^2}u\,d\sigma.
\]
For background on Riesz potentials see \cite{LL,Stein}. In a comparison of two traces of finite energy we take
\[
 \sigma=\frac{\mu_0+\tilde\mu_0}{2}.
\]
By symmetry of the kernel,
\begin{equation}\label{pot}
 \|\tilde\mu_0\|_{H^{-1/2}}^2-\|\mu_0\|_{H^{-1/2}}^2
 =2\int_{\mathbb R^2}u\,d(\tilde\mu_0-\mu_0).
\end{equation}
All parts of a comparison use the potential of the same average trace.
If the barycenter changes, we translate the entire competitor back.
Both terms in the energy are invariant under this translation.

We recall the case $\alpha=8/5$ of the potential estimate in \cite{CGO}.
\begin{lemma}[\protect{\cite[Proposition 4.4]{CGO}}]\label{holder}
Let $\sigma$ be a finite positive measure on $\mathbb R^2$ satisfying
\[
 \sigma(B(x,r))\le Mr^{8/5}\qquad(x\in\operatorname{supp}\sigma,\ r>0).
\]
Then its potential satisfies
\[
 |u(x)-u(y)|\lesssim M|x-y|^{3/5}\qquad(x,y\in\mathbb R^2).
\]
\end{lemma}

\subsection{Representation by paths}
For background on branched transport see \cite{BCM,CDM,Xia}.
The dynamic formulation is discussed in \cite{BBS}, and its relation
to transport along paths in \cite{Peg}. We need a path representation
before we know that the support is compact.

Fix a minimizer of \eqref{eq:halfspace} and its minimizing flux $m$. On every bounded time interval the velocity satisfies
\[
 \int_{\mathbb R^2\times(a,b)}\left|\frac{dm}{d\mu}\right|^2d\mu=E(\mu,(a,b))<\infty.
\]
The superposition principle \cite[Theorem 8.2.1]{AGS} gives a probability distribution of absolutely continuous paths with law $\mu_s$ at time $s$ and
\[
 \dot X(s)=\frac{dm}{d\mu}(X(s),s)\quad\text{for almost every }s.
\]
Conditioning on the common endpoint, we concatenate these distributions on successive unit intervals. The mean of
\[
 \int_a^b|\dot X(s)|^2\,ds
\]
is exactly $E(\mu,(a,b))$.

Conversely, taking the conditional mean velocity at each position
gives a flux satisfying the continuity equation. By Jensen's inequality
its action is at most the mean action of the paths. We can therefore
replace a family of paths up to time $T$ provided we keep its marginal
at $T$ fixed.

When groups meet, the cost of the new slice is bounded using
\[
 \sqrt{\varphi_i+\varphi_j}\le\sqrt{\varphi_i}+\sqrt{\varphi_j}.
\]
Thus an upper bound for the new perimeter is obtained by keeping
the old perimeter for the paths we retain and adding the full cost
of the new branches.

We denote the resulting probability measure on paths by \(\eta\).
In particular, for any Borel set \(A\subset\mathbb R^2\),
\[
 \nu_{t,y}(A)=\eta\{X:X(0)\in A,\ X(t)=y\}.
\]
All path comparisons below use this choice of \(\eta\).

\subsection{A local construction}
In Section~3 we shall need the exact cost of moving the barycenters.
We separate this motion from the construction of \cite[Lemma 5.1]{CGK},
following the shift argument of \cite[Lemma 3.2]{CGO}.

\begin{lemma}\label{join}
Let $\mu_-,\mu_+$ have mass $\Phi>0$ and be supported in balls of radius $r$, possibly with different centers. They can be joined in time $T>0$ by paths such that
\[
 \int_0^T\sum_i\sqrt{\varphi_i(t)}\,dt\le CT\sqrt\Phi
\]
and the total action is at most
\[
 \frac1{T\Phi}\left|\int x\,d(\mu_+-\mu_-)\right|^2+C\frac{\Phi r^2}T.
\]
\end{lemma}
\begin{proof}
Translate each measure by the negative of its barycenter. Each centered measure is supported in $B_{2r}$. We first join one of them to $\Phi\delta_0$ in time $T/2$.

Subdivide the square $[-2r,2r]^2$ into dyadic squares. At each level put the mass of every nonempty square at its barycenter. Move from level $k+1$ to level $k$ along straight segments in time $T3^{-k}/3$. The fine levels accumulate at the initial time since
\[
 \sum_{k\ge0}\frac T3\,3^{-k}=\frac T2.
\]
The approximation at level $k$ moves each point by at most $Cr2^{-k}$, so the measures converge to the required trace in $W_2$.

Each segment at this step has length at most $Cr2^{-k}$. The total action is therefore bounded by
\[
 C\sum_{k\ge0}\frac{\Phi r^2\,4^{-k}}{T\,3^{-k}}\lesssim\frac{\Phi r^2}T.
\]
There are at most $4^{k+1}$ segments at this step. By Cauchy--Schwarz,
\[
 \sum_i\sqrt{\varphi_i(t)}\le 2^{k+1}\sqrt\Phi.
\]
Integration in time gives
\[
 \int_0^{T/2}\sum_i\sqrt{\varphi_i(t)}\,dt
 \lesssim T\sqrt\Phi\sum_{k\ge0}(2/3)^k\lesssim T\sqrt\Phi.
\]
Reverse the construction for the other measure on $(T/2,T)$. The barycenter is zero throughout the centered construction. Hence
\[
 \sum_i\varphi_i(t)\dot X_i(t)=0\quad\text{for almost every }t.
\]
Translate each slice by the affine interpolation of the original barycenters. The cross term in the action vanishes, and the increase is
\[
 T\Phi\left|\frac1{T\Phi}\int x\,d(\mu_+-\mu_-)\right|^2
 =\frac1{T\Phi}\left|\int x\,d(\mu_+-\mu_-)\right|^2.
\]
The translation preserves the masses of the atoms.
\end{proof}

\section{The upper mass bound}

\subsection{Spreading the boundary measure}
We spread the starting points by averaging against the Poisson
kernel. Truncating the kernel limits the distance each point moves.

\begin{lemma}\label{spreading}
Let \(\sigma\) be a finite positive measure, let \(u\) be its potential,
and suppose that for some \(r,\Phi>0\),
\begin{equation}\label{growth}
 \sigma(B_r)\ge\frac\Phi2,\qquad \sigma(B_R)\le3\Phi(R/r)^{8/5}\quad(R\ge r).
\end{equation}
There are absolute constants \(M>1\) and \(c>0\) such that for
every \(x\in B_r\),
\begin{equation}\label{spread}
 \frac1{1-(1+M^2)^{-1/2}}\int_{B_{Mr}}u(x+h)\frac{r\,dh}{2\pi(r^2+|h|^2)^{3/2}}
 \le u(x)-c\frac\Phi r.
\end{equation}
\end{lemma}
\begin{proof}
It suffices to treat $u(x)<\infty$. Rescaling lengths by $r$ and masses by $\Phi$ reduces the proof to $r=\Phi=1$. The missing mass of the kernel is
\[
 \int_M^\infty\frac{s\,ds}{(1+s^2)^{3/2}}=\frac1{\sqrt{1+M^2}}.
\]
The unrestricted average of the Coulomb kernel is
\[
 \int_{\mathbb R^2}\frac1{|x+h-y|}\frac{dh}{2\pi(1+|h|^2)^{3/2}}
 =\frac1{\sqrt{1+|x-y|^2}}.
\]
Indeed, integrating the Poisson kernel over positive heights gives
\[
 \int_0^\infty\frac{s\,ds}{2\pi(s^2+|x-y|^2)^{3/2}}=\frac1{2\pi|x-y|}.
\]
Convolution with the kernel of height one changes the lower limit to one by the Poisson semigroup law \cite[Chapter III]{Stein}.

By positivity, the normalized truncated average is at most $(1+C/M)$ times the unrestricted average. For $0<|x-y|\le2$ and $M$ large, the change in the kernel is at most
\[
 \frac{1+C/M}{\sqrt{1+|x-y|^2}}-\frac1{|x-y|}\le-c.
\]
This region contains $B_1$ up to the point $x$, which carries no mass. By \eqref{growth} its contribution is at most $-c/2$.

For $2<|x-y|\le2M$ we use
\[
 \frac{1+C/M}{\sqrt{1+|x-y|^2}}-\frac1{|x-y|}\le\frac C{M|x-y|}.
\]
Since $B(x,2^{j+1})\subset B_{1+2^{j+1}}$, the contribution of these annuli is at most
\[
 \frac CM\sum_{2\le2^j\le2M}\frac{\sigma(B_{1+2^{j+1}})}{2^j}
 \lesssim\frac1M\sum_{2\le2^j\le2M}(2^j)^{3/5}\lesssim M^{-2/5}.
\]
For $|x-y|>2M$ we use the symmetry of the truncated kernel. The linear term in Taylor's formula integrates to zero, and
\[
 \left|\frac1{|x+h-y|}+\frac1{|x-h-y|}-\frac2{|x-y|}\right|
 \lesssim\frac{|h|^2}{|x-y|^3}\qquad(|h|\le M).
\]
The second moment of the truncated kernel is bounded by
\[
 \int_0^M\frac{s^3\,ds}{(1+s^2)^{3/2}}\le M.
\]
The remaining contribution is thus bounded by
\[
 CM\sum_{j\ge1}\frac{\sigma(B_{1+2^{j+1}M})}{(2^jM)^3}
 \lesssim M\sum_{j\ge1}(2^jM)^{-7/5}\lesssim M^{-2/5}.
\]
Fix $M$ so that the two errors sum to at most $c/4$. Restoring the factor $\Phi/r$ gives \eqref{spread} with a smaller $c$.
\end{proof}

\subsection{A comparison adapted to the destinations}
We place the center of the disk at the origin. As in Section~2,
one common translation after the comparison restores the prescribed
barycenter without changing the energy.

\begin{lemma}\label{compare}
Let \(\mu\) be a minimizer, expressed in these coordinates, and assume
\[
 \Phi=\mu_0(B_r)>0,\qquad \mu_0(B_R)\le 2\Phi(R/r)^{8/5}\quad(R\ge r).
\]
There is a competitor \(\tilde\mu\) of the same mass with
\[
 \mathcal E(\tilde\mu)-\mathcal E(\mu)
 \le -c\frac{\Phi^2}{r}+C\frac{r^3}{\sqrt{\Phi}}
                   +C\frac{r^7}{\Phi^3}.
\]
\end{lemma}
\begin{proof}
Only paths starting in \(B_r\) are changed. Their distribution at
time \(T\) stays fixed. Before recentering, the mass of any disk
increases by at most \(\Phi\), so the average trace
\(\sigma=(\mu_0+\tilde\mu_0)/2\) satisfies \eqref{growth}.
Throughout the proof \(u\) denotes the potential of this average
trace after all replacements. We choose the groups of paths and
their new starting distributions independently of \(u\).

\step{1}{Nearby destinations}
We take $T$ to be a large absolute multiple of $r^3/\Phi$ and
first treat paths from $B_r$ to $B_{R_0}$ at time $T$, with
$R_0\ge4r$ to be fixed below. To control the cost of spreading
the starting points, we keep paths with nearby destinations together.

We partition $B_{R_0}$ into at most $C(R_0/r)^2$ cells of diameter
at most $r$. The paths ending in one cell form a group of mass
$\varphi_i$. For each group we convolve the initial measure with
the probability in \eqref{spread} and keep the final measure fixed.

The convolution preserves the barycenter by symmetry. With $\mu_-$ and $\mu_+$ denoting the old endpoints of this group, the action of the old paths is at least
\[
 \frac{W_2^2(\mu_-,\mu_+)}T\ge
 \frac1{T\varphi_i}\left|\int x\,d(\mu_+-\mu_-)\right|^2.
\]
The inequality follows from Cauchy--Schwarz applied to a coupling.
The right-hand side is exactly the barycenter term in Lemma~\ref{join}.

The new initial measure is supported in $B_{(M+1)r}$. By Lemma~\ref{join} the excess action is at most
\[
 C(M+1)^2\frac{\varphi_i r^2}T\le c\frac{\varphi_i\Phi}r,
\]
where we now fix the multiple in the choice of $T$. By \eqref{pot} and \eqref{spread} the boundary contribution is at most
\[
 -2c\frac{\varphi_i\Phi}r.
\]
For the new branches, Cauchy--Schwarz over the cells gives
\[
 T\sum_i\sqrt{\varphi_i}\le CT\frac{R_0}r\left(\sum_i\varphi_i\right)^{1/2}
 \le CT\frac{R_0}r\sqrt\Phi.
\]
Thus the nearby groups contribute at most
\begin{equation}\label{near}
 -c\frac\Phi r\sum_i\varphi_i+CT\sqrt\Phi\frac{R_0}r
\end{equation}
to the change in energy. We have charged the full perimeter of the new paths, including any part they share with the unchanged paths.

\step{2}{Distant destinations}
For paths ending far from the disk, we can save more by starting
near the destination. We choose the size of the new starting disk
in proportion to the distance traveled.
For $R=2^jR_0$, $j\ge0$, partition $B_{2R}\setminus B_R$ into at most $C_\delta$ cells of diameter at most $\delta R$, where $0<\delta<1/4$. In each occupied cell choose a point $X$. Replace the starting distribution of that group by the uniform measure of the same mass $\varphi_i$ on $B(X,\delta R)$.

Every old path in the group traveled a distance at least $R-r$. The old action is thus at least
\[
 \frac{(R-r)^2\varphi_i}T\ge\frac{R^2\varphi_i}{4T}.
\]
The two new endpoint measures are supported in the same ball. By Lemma~\ref{join} the new action is at most
\[
 C\frac{\delta^2R^2\varphi_i}T\le\frac{R^2\varphi_i}{8T},
\]
where we have fixed $\delta$ sufficiently small.

To estimate the boundary cost we claim that for $x\in B_r$,
\begin{equation}\label{far}
 \frac1{\pi\delta^2R^2}\int_{B(X,\delta R)}u(y)\,dy-u(x)
 \le C_\delta\frac\Phi r(R/r)^{3/5}.
\end{equation}
For a source at $z\in B_{8R}$ we use the integral over a disk centered at $z$ to bound the average,
\[
 \frac1{\pi\delta^2R^2}\int_{B(X,\delta R)}\frac{dy}{|y-z|}
 \le\frac1{\pi\delta^2R^2}\int_{B(z,\delta R)}\frac{dy}{|y-z|}=\frac2{\delta R}.
\]
The corresponding part of the difference in \eqref{far} is at most
\[
 \frac{2\sigma(B_{8R})}{\delta R}\lesssim\frac\Phi{\delta r}(R/r)^{3/5}
\]
by \eqref{growth}.

For $|z|\ge8R$ and $y\in B(X,\delta R)$ we have $|y|\le3R$. The mean value theorem yields
\[
 \left|\frac1{|y-z|}-\frac1{|x-z|}\right|\lesssim\frac R{|z|^2}.
\]
Summing over the outer annuli and using \eqref{growth} once more gives
\[
 R\sum_{j\ge3}\frac{\sigma(B_{2^{j+1}R})}{(2^jR)^2}
 \lesssim\frac\Phi r(R/r)^{3/5}\sum_{j\ge3}2^{-2j/5}.
\]
This proves \eqref{far}.

Since $T\sim r^3/\Phi$, the ratio of the boundary cost per unit mass to the kinetic saving is bounded by
\[
 C_\delta\frac{T\Phi}{rR^2}(R/r)^{3/5}\lesssim C_\delta(r/R)^{7/5}.
\]
Fix $R_0/r$ so large that for every $R\ge R_0$,
\[
 2C_\delta\frac\Phi r(R/r)^{3/5}\le\frac{R^2}{16T},\qquad
 \frac{R_0^2}{32T}\ge c\frac\Phi r.
\]
The factor two comes from \eqref{pot}. Including the new perimeter, we bound the change for this cell by
\[
 -\frac{R^2\varphi_i}{16T}+CT\sqrt{\varphi_i}
 \le-\frac{R^2\varphi_i}{32T}+C\frac{T^3}{R^2},
\]
where we used Young's inequality. The first term on the right is at most $-c\varphi_i\Phi/r$. Since the number of cells per annulus is bounded, the errors sum to at most
\[
 CT^3\sum_{j\ge0}(2^jR_0)^{-2}\lesssim\frac{T^3}{R_0^2}.
\]

\step{3}{Admissibility and total cost}
It remains to justify the simultaneous replacement of countably
many groups. In the following sums $R$ denotes the inner radius
of the annulus containing the $i$-th distant cell. Since the second
moment at time $T$ is finite,
\[
 \sum_iR^2\varphi_i\le\int_{\mathbb R^2}|x|^2\,d\mu_T(x)<\infty.
\]
Thus the new action and the second moment of the new trace are finite. For the perimeter, Cauchy--Schwarz gives
\[
 \sum_i\sqrt{\varphi_i}\le\left(\sum_iR^2\varphi_i\right)^{1/2}
 \left(\sum_iR^{-2}\right)^{1/2}<\infty.
\]
The new portion of the trace has density bounded by
\[
 C\frac\Phi{r^2}+\frac\Phi{\pi\delta^2R_0^2}.
\]
It has finite boundary energy by \cite[Proposition 2.1]{CGO}. The remaining portion is dominated by $\mu_0$. Consequently \eqref{pot} applies to the complete competitor and accounts for the interactions between all the groups.

In detail, if \(\rho_i\) and \(\tilde\rho_i\) are the old and new
initial measures of the changed groups, then
\[
 2\int u\,d(\tilde\mu_0-\mu_0)
 =2\sum_i\left(\int u\,d\tilde\rho_i-\int u\,d\rho_i\right).
\]
Both sums of nonnegative integrals are finite, since their sum before
multiplication by two is bounded by \(2\int u\,d\sigma\).
The common potential \(u\) accounts for all interactions between
groups. Conditioning on position at \(T\) joins the new paths
and the unchanged ones to the original continuation. Since the
modified groups carry total mass \(\Phi\), adding the estimates
for the distant cells to \eqref{near} gives
\[
 \mathcal E(\tilde\mu)-\mathcal E(\mu)
 \le-c\frac{\Phi^2}r+CT\sqrt\Phi\frac{R_0}r+C\frac{T^3}{R_0^2}.
\]
Now use \(R_0\sim r\) and \(T\sim r^3/\Phi\).
\end{proof}

\subsection{Proof of the upper bound}
\begin{proposition}\label{upper}
For every $x_0\in\mathbb R^2$ and $r>0$,
\[
 \mu_0(B(x_0,r))\lesssim r^{8/5}.
\]
\end{proposition}
\begin{proof}
Fix \(x_0\) and \(a>0\) with \(\mu_0(B(x_0,a))>0\). Put
\[
 Q=\sup_{R\ge a}R^{-8/5}\mu_0(B(x_0,R))\le a^{-8/5}.
\]
Choose \(r\ge a\) with \(\Phi=\mu_0(B(x_0,r))\ge Qr^{8/5}/2\).
Then \(\mu_0(B(x_0,R))\le 2\Phi(R/r)^{8/5}\) for \(R\ge r\).
By minimality and Lemma~\ref{compare},
\[
 c\frac{\Phi^2}r\le C\frac{r^3}{\sqrt\Phi}+C\frac{r^7}{\Phi^3}.
\]
Dividing by $\Phi^2/r$, we find
\[
 c\le C\frac{r^4}{\Phi^{5/2}}+C\left(\frac{r^4}{\Phi^{5/2}}\right)^2.
\]
It follows that \(\Phi\lesssim r^{8/5}\). Hence \(Q\lesssim1\),
which gives the estimate at the original radius \(a\).
\end{proof}

\section{Energy estimates along paths}
\subsection{The tree structure}
We first explain why paths that meet stay together as we follow
them into the sample. For finite samples the no-loop argument appears
in \cite[Lemma 5.8]{CGOS}, \cite[Lemma 2.3]{CGK} and
\cite[Lemma 3.5]{CGO}. In the half-space we need to find a common
endpoint at a later time. Finite energy supplies one for a positive
fraction of each of two prescribed groups.
\begin{lemma}\label{loop}
Fix $0<s<T$. Almost all paths passing through a given atom at time $s$ have the same position at time $T$.
\end{lemma}
\begin{proof}
Since $P(\mu,(0,\infty))<\infty$, along a sequence of atomic slices with $t\to\infty$ we have
\[
 \sum_i\sqrt{\varphi_i(t)}\longrightarrow1.
\]
At each such slice,
\[
 1=\sum_i\varphi_i(t)\le\left(\max_i\varphi_i(t)\right)^{1/2}\sum_i\sqrt{\varphi_i(t)}.
\]
Consequently the largest mass tends to one.

Suppose that two disjoint sets at time $T$ receive positive mass from the same atom at $s$. Choose one of the above times $t>T$ so that
\[
 1-\max_i\varphi_i(t)
\]
is smaller than the mass of either group. Both groups still have positive mass after restriction to paths passing through the largest atom at $t$.

Normalize each restricted group to have mass one. On $[s,t]$ add to the original path distribution a small multiple of the difference of the two normalized groups. Make a second comparison by subtracting the same multiple. Both distributions are nonnegative for a sufficiently small multiple.
The perturbation has zero marginals at \(s\) and \(t\), since both
normalized groups start and end at the same two atoms. We may thus
attach the original paths outside \([s,t]\) by conditioning at the
two endpoints.

Write $\tilde\mu$ for the first comparison. The other has slices $2\mu-\tilde\mu$. The mean of the two path actions equals the old action by linearity. In particular,
\[
 \frac{E(\tilde\mu,(s,t))+E(2\mu-\tilde\mu,(s,t))}2\le E(\mu,(s,t)).
\]
At \(T\) the two groups lie in disjoint sets, so the new marginals
differ. A bounded continuous function separates these marginals.
By narrow continuity its two integrals remain distinct on an open
interval about \(T\). The new marginals are dominated by $2\mu$ and so are atomic at almost every time there.

For almost every $a$ in this interval the masses differ at some atom $X_i$. Strict concavity at that atom gives
\[
 \frac{\sqrt{\tilde\mu_a(\{X_i\})}+\sqrt{2\varphi_i-\tilde\mu_a(\{X_i\})}}2<\sqrt{\varphi_i}.
\]
At all other atoms the weak inequality holds. Summing and integrating gives
\[
 \frac{P(\tilde\mu,(s,t))+P(2\mu-\tilde\mu,(s,t))}2<P(\mu,(s,t)).
\]
Both boundary traces are unchanged. This contradicts minimality.
\end{proof}

Along a path $X$ we use $\varphi_i(s)$ for the mass of the atom occupied at $s$, with the index read at that slice. Lemma~\ref{loop} implies that for each pair of atomic times $0<s<T$,
\begin{equation}\label{mono}
 \varphi_i(s)\le\varphi_i(T)\qquad\text{along almost every path}.
\end{equation}
For a fixed terminal atom the same inequality holds along almost every path reaching it for almost every $s<T$. Indeed, the occupied mass is measurable since
\[
 \mu_s(\{X(s)\})=\lim_{r\downarrow0}\mu_s(B(X(s),r)),
\]
so we can apply Fubini's theorem.

\subsection{The energy of a family of branches}
\begin{figure}[htbp]
\centering
\begin{tikzpicture}[font=\small,line cap=round,line join=round]
\foreach \shift/\scale in {0/1,4.75/.5}{
 \begin{scope}[xshift=\shift cm]
 \draw (-1.65,0)--(1.65,0);
 \draw[dotted] (-1.65,-2.35)--(1.65,-2.35);
 \draw[thin,<->] (-1.78,0)--(-1.78,-2.35) node[midway,left] {\(T\)};
 \draw[line width=1.2pt] (0,-2.35)--(0,{-1.88*\scale});
 \foreach \a in {-1,1}{
  \draw[thick] (0,{-1.88*\scale})--({.86*\a*\scale},{-.80*\scale});
  \foreach \b in {-1,1}{
   \draw ({.86*\a*\scale},{-.80*\scale})--({(.86*\a+.52*\b)*\scale},0);
   \fill ({(.86*\a+.52*\b)*\scale},0) circle(1.15pt);
  }
 }
 \fill (0,-2.35) circle(1.5pt) node[below] {\(y\)};
 \end{scope}
}
\draw[dashed] (4.75,-1.175)--(6.18,-1.175);
\fill (4.75,-1.175) circle(1.25pt);
\draw[<->] (6.12,0)--(6.12,-1.175) node[midway,left] {\(T/2\)};
\begin{scope}[xshift=9.38cm]
\draw (0,-1.17) circle(1.25);
\fill (0,-1.17) circle(1.15pt) node[below] {\(y\)};
\foreach \x/\y in {-.98/-.96,-.86/-.76,-.78/-.84,-.69/-.78,-.44/-1.78,-.33/-1.69,-.27/-1.87,.46/-.39,.54/-.51,.59/-.36,.79/-1.24,.95/-1.29,.86/-1.42,.74/-1.44}{
 \fill (\x,\y) circle(1.25pt);
}
\draw[densely dashed] (-.98,-.96)--(.95,-1.29);
\node[anchor=north] at (0,-2.42) {\(S_{T,y}\)};
\end{scope}
\node at (0,-3.13) {(a) Original paths};
\node at (4.75,-3.13) {(b) Competitor};
\node at (9.38,-3.13) {(c) Surface support};
\end{tikzpicture}
\caption{Paths reaching \(y\) at depth \(T\). In (b) both coordinates
are contracted by \(1/2\) about \((y,0)\), and the paths continue
vertically from depth \(T/2\) to \(T\). Panel (c) shows the original
starting points in plan view. The enclosing disk has radius
\(CT^{5/7}\). The dots indicate portions of the support.}
\label{fig:contract}
\end{figure}
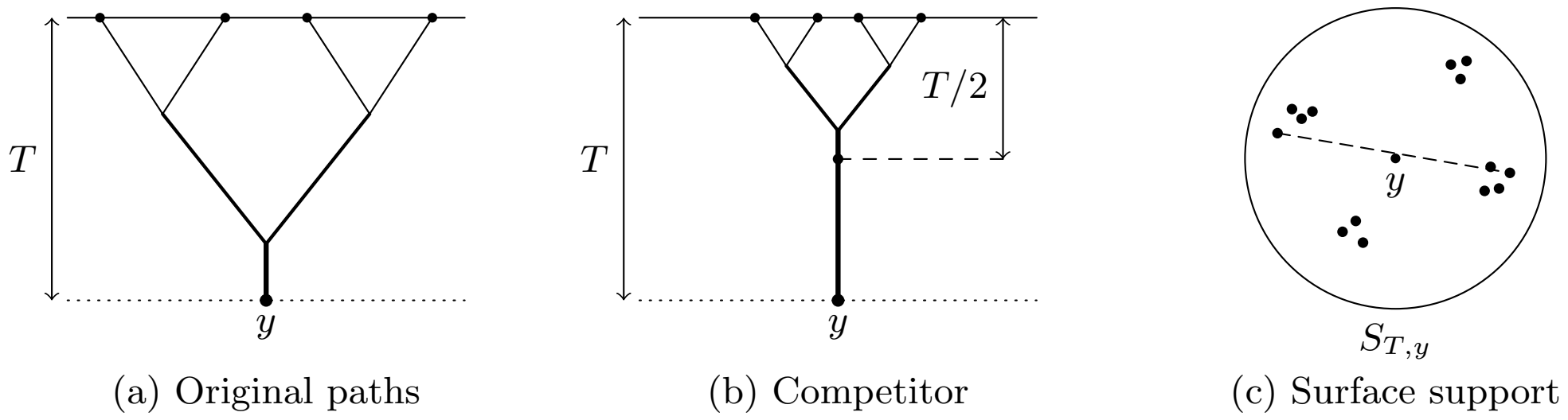

For paths reaching a common atom, we bound the average cost
per unit of flux independently of the mass of the atom.
\begin{lemma}\label{subsystem}
Suppose that $\mu_T(\{y\})=\Phi>0$. Let $\mu'$ be the subsystem of paths reaching $y$ at $T$. Then
\begin{equation}\label{subcost}
 I(\mu',(0,T))\lesssim\Phi T^{3/7}.
\end{equation}
\end{lemma}
\begin{proof}
The comparison in Figure~\ref{fig:contract} leaves all paths
outside the family unchanged. It shortens both the time spent
branching and the distance traveled by a factor of two.
Until time $T$ replace each path of the subsystem by
\[
 s\longmapsto\begin{cases}
 y+\dfrac{X(2s)-y}2,&0\le s\le T/2,\\[4pt]
 y,&T/2<s\le T.
 \end{cases}
\]
Since $X(T)=y$, the two parts meet at $T/2$. For the action we obtain
\[
 \int_0^{T/2}\left|\frac d{ds}\left(y+\frac{X(2s)-y}2\right)\right|^2ds
 =\int_0^{T/2}|\dot X(2s)|^2\,ds=\frac12\int_0^T|\dot X(s)|^2\,ds.
\]
The spatial contraction preserves the atomic masses in the first half. In the second half there is a single atom of mass $\Phi$. Summing only over the subsystem, the new integrated cost of the atoms is
\[
 \int_0^{T/2}\sum_i\sqrt{\varphi_i(2s)}\,ds+\frac T2\sqrt\Phi
 =\frac12\int_0^T\sum_i\sqrt{\varphi_i(s)}\,ds+\frac T2\sqrt\Phi.
\]
Subtracting $T\sqrt\Phi$ halves its perimeter term.

By Lemma~\ref{loop}, at almost every earlier time each atom belongs entirely to the subsystem or to its complement. Thus the old sum of square roots is additive over the two parts. The old action on the subsystem is $E(\mu',(0,T))$. Indeed, any cheaper flux for $\mu'$ could be combined with the complementary flux to reduce the action of $\mu$. Subadditivity for the new sum now gives
\[
 I(\tilde\mu)-I(\mu)\le-\frac12 I(\mu',(0,T)).
\]
By Proposition~\ref{upper}, $\mu'_0\le\mu_0$ satisfies the upper mass bound. The inverse image of a ball of radius $r$ under the contraction is a ball of radius $2r$. Hence for the average trace in \eqref{pot},
\[
 \sigma(B(x,r))\lesssim r^{8/5}+(2r)^{8/5}\lesssim r^{8/5}.
\]
Applying Lemma~\ref{holder} we obtain
\[
 u\left(y+\frac{x-y}2\right)-u(x)\lesssim |x-y|^{3/5}.
\]
Minimality and \eqref{pot} now yield
\[
 \begin{aligned}
 \frac12 I(\mu',(0,T))&\le2\int\left(u\left(y+\frac{x-y}2\right)-u(x)\right)d\mu'_0(x)\\
 &\lesssim\int|x-y|^{3/5}\,d\mu'_0(x).
 \end{aligned}
\]
Since $\mu'_T=\Phi\delta_y$, the transport bound \eqref{w2} gives
\[
 \int|x-y|^2\,d\mu'_0(x)=W_2^2(\mu'_0,\Phi\delta_y)\le TE(\mu',(0,T)).
\]
H\"older's inequality therefore implies
\[
 I(\mu',(0,T))\lesssim\Phi^{7/10}\big(TE(\mu',(0,T))\big)^{3/10}.
\]
Using $E(\mu',(0,T))\le I(\mu',(0,T))$ and dividing in the positive case, we find
\[
 I(\mu',(0,T))^{7/10}\lesssim\Phi^{7/10}T^{3/10}.
\]
Raising both sides to the power $10/7$ proves \eqref{subcost}.
\end{proof}

\subsection{The energy along a single path}
The preceding lemma bounds the average cost of the paths reaching
one atom. To estimate the cost of a single path, we vary its weight
relative to the other paths in the family.

In classical branched transport the landscape function measures
the cost along a path \cite{BS1,Land}. Applications include irrigation
patterns \cite{BS2}, shape optimization \cite{PSX} and quantization
\cite{PP}. Here we adapt the first variation of
\cite[Proposition 3.11]{CGO} to a family with a common endpoint.
The variation leaves the other paths unchanged and requires no
bound on the support.
\begin{proposition}\label{single}
Let $\mu_T(\{y\})=\Phi>0$. Almost every path reaching $y$ at $T$ satisfies
\begin{equation}\label{pathcost}
 \int_0^T\left(|\dot X(s)|^2+\frac12\big(\varphi_i(s)^{-1/2}-\Phi^{-1/2}\big)\right)ds\lesssim T^{3/7}.
\end{equation}
\end{proposition}
\begin{proof}
\textit{Step 1. Variation of the weights.}
Let $u$ now denote the potential of $\mu_0$. On the family of
paths reaching $y$, take a bounded measurable function $\psi$
of mean zero. On $[0,T]$ multiply the weights in this family by
\[
 1+\varepsilon\psi,\qquad |\varepsilon|\,\|\psi\|_\infty\le\frac12.
\]
The marginal at $T$ is unchanged since all the paths end at $y$. The new trace is dominated by $3\mu_0/2$ and has finite energy. As in Section~2, we may translate the competitor to restore its barycenter.

At an occupied atom $X_i$ of mass $\varphi_i$ at time $s$ we have
\[
 |\tilde\mu_s(\{X_i\})-\varphi_i|\le|\varepsilon|\,\|\psi\|_\infty\varphi_i.
\]
Rationalizing the difference of square roots gives
\[
 \left|\frac{\sqrt{\tilde\mu_s(\{X_i\})}-\sqrt{\varphi_i}}\varepsilon\right|
 \le\|\psi\|_\infty\frac{\varphi_i}{\sqrt{\tilde\mu_s(\{X_i\})}+\sqrt{\varphi_i}}
 \le\|\psi\|_\infty\sqrt{\varphi_i}.
\]
The majorant is summable in space and integrable in time since
\[
 \int_0^T\sum_i\sqrt{\varphi_i(s)}\,ds=P(\mu,(0,T))+T<\infty.
\]
Dominated convergence allows us to differentiate under the sum
and integral. At each atom the derivative of the square root is
the variation of the mass times $1/(2\sqrt{\varphi_i})$.
Extend \(\psi\) by zero outside the family. For almost every
\(s<T\) the derivative of the sum over all atoms is
\[
 \sum_i\frac{1}{2\sqrt{\varphi_i(s)}}
     \int_{\{X(s)=X_i(s)\}}\psi(X)\,d\eta(X)
 =\int\frac{\psi(X)}{2\sqrt{\mu_s(\{X(s)\})}}\,d\eta(X).
\]

The path action is linear in the weights. For the boundary term, expansion of the quadratic form gives
\[
 \|\tilde\mu_0\|_{H^{-1/2}}^2-\|\mu_0\|_{H^{-1/2}}^2
 =2\int u\,d(\tilde\mu_0-\mu_0)+\|\tilde\mu_0-\mu_0\|_{H^{-1/2}}^2.
\]
The last term is of order $\varepsilon^2$ because the total variation of the difference is bounded by $|\varepsilon|\|\psi\|_\infty\mu_0$.

The sum of the path action, perimeter and boundary energy is an upper bound for the competitor's energy, with equality at $\varepsilon=0$. Both signs of $\varepsilon$ are admissible. Hence its derivative at zero vanishes. Equivalently, the integral of
\[
 \psi\left[2u(X(0))+\int_0^T\left(|\dot X(s)|^2+\frac1{2\sqrt{\varphi_i(s)}}\right)ds\right]
\]
over the original group is zero. Testing with indicators minus their means shows that for some constant $K$ depending on the terminal atom,
\begin{equation}\label{variation}
 2u(X(0))+\int_0^T\left(|\dot X(s)|^2+\frac1{2\sqrt{\varphi_i(s)}}\right)ds=K
\end{equation}
along almost every path in the group.

\step{2}{Averaging over the group}
At almost every time the group consists of whole atoms by Lemma~\ref{loop}. On these atoms,
\[
 \sum_i\varphi_i(s)\big(\varphi_i(s)^{-1/2}-\Phi^{-1/2}\big)
 =\sum_i\sqrt{\varphi_i(s)}-\sqrt\Phi.
\]
Subtracting $2u(y)+T/(2\sqrt\Phi)$ from \eqref{variation} and averaging, we obtain
\[
 \begin{aligned}
 K-2u(y)-\frac T{2\sqrt\Phi}
 &=\frac2\Phi\int\big(u(x)-u(y)\big)\,d\mu'_0(x)\\
 &\quad+\frac1\Phi\left(E(\mu',(0,T))+\frac12P(\mu',(0,T))\right).
 \end{aligned}
\]
By Lemma~\ref{holder} and the moment estimate in Lemma~\ref{subsystem},
\[
 \frac1\Phi\int|u(x)-u(y)|\,d\mu'_0(x)
 \lesssim\left(\frac{TE(\mu',(0,T))}\Phi\right)^{3/10}\lesssim T^{3/7}.
\]
The last inequality uses \eqref{subcost}, which also controls the second term in the average. Thus
\[
 K-2u(y)-\frac T{2\sqrt\Phi}\lesssim T^{3/7}.
\]

\step{3}{Returning to a single path}
Since $X(T)=y$, Cauchy--Schwarz gives
\[
 |X(0)-y|^2\le T\int_0^T|\dot X(s)|^2\,ds.
\]
By Lemma~\ref{holder} and Young's inequality with exponents $10/3$ and $10/7$,
\[
 \begin{aligned}
 2|u(X(0))-u(y)|&\le C\left(T\int_0^T|\dot X(s)|^2\,ds\right)^{3/10}\\
 &\le\tfrac12\int_0^T|\dot X(s)|^2\,ds+C'T^{3/7}.
 \end{aligned}
\]
Substitution in \eqref{variation} yields
\[
 \frac12\int_0^T|\dot X(s)|^2\,ds+
 \frac12\int_0^T\big(\varphi_i(s)^{-1/2}-\Phi^{-1/2}\big)\,ds\lesssim T^{3/7}.
\]
Since the second integrand is nonnegative by \eqref{mono},
this implies \eqref{pathcost}.
\end{proof}

\section{The lower mass bound and branching}
\subsection{Displacement and branch flux}
The kinetic term bounds the displacement directly. To bound
the branch mass from below, we sum the estimates for the second
term over dyadic depths towards the interior.
\begin{lemma}\label{dyadlemma}
For almost every \(t>0\), almost every path satisfies
\(|X(t)-X(0)|\le Ct^{5/7}\), and every atom at depth \(t\) satisfies
\(\varphi_i(t)^{-1/2}\le 1+Ct^{-4/7}\).
\end{lemma}
\begin{proof}
Choose $t>0$ so that the slice at $2^jt$ is atomic for each
integer $j\ge0$. Only a null set of times is excluded.

Apply Proposition~\ref{single} to each atom at time $t$. By \eqref{mono}, the second term in \eqref{pathcost} is nonnegative. Hence along almost every path,
\[
 |X(t)-X(0)|^2\le t\int_0^t|\dot X(s)|^2\,ds\lesssim t^{10/7}.
\]
Taking square roots gives
\begin{equation}\label{displacement}
 |X(t)-X(0)|\le Ct^{5/7}.
\end{equation}
Next apply Proposition~\ref{single} at time $2t$. For almost every $s\in(0,t)$, \eqref{mono} gives
\[
 \varphi_i(s)^{-1/2}\ge\varphi_i(t)^{-1/2}\ge\varphi_i(2t)^{-1/2}.
\]
Restricting the multiplicity integral in \eqref{pathcost} to $(0,t)$, we find
\[
 \frac t2\big(\varphi_i(t)^{-1/2}-\varphi_i(2t)^{-1/2}\big)\lesssim(2t)^{3/7}.
\]
Rescaling the time in this inequality yields
\begin{equation}\label{dyadic}
 \varphi_i(2^jt)^{-1/2}-\varphi_i(2^{j+1}t)^{-1/2}\lesssim (2^jt)^{-4/7}.
\end{equation}
To sum these inequalities we use the fact that, along almost every path,
\[
 \lim_{j\to\infty}\varphi_i(2^jt)=1.
\]
Indeed, choose the late slices in the proof of Lemma~\ref{loop}
so that at the $k$-th slice the mass outside the largest atom is
at most $2^{-k}$. Since $\sum_{k\ge1}2^{-k}<\infty$, almost every
path passes through all but finitely many of these largest atoms.
Once a path passes through the largest atom at the $k$-th slice,
the mass it carries at each subsequent dyadic time is at least
$1-2^{-k}$ by Lemma~\ref{loop}, up to a null set of paths.
Only countably many pairs of times are involved.

Summing \eqref{dyadic} gives
\begin{equation}\label{mass}
 \varphi_i(t)^{-1/2}\le 1+C\sum_{j\ge0}(2^jt)^{-4/7}\le 1+C't^{-4/7}.
\end{equation}
The exceptional set of paths has zero mass, whereas the paths
through each atom have positive mass. Thus \eqref{mass} holds for
every atom at the chosen time. In particular,
\[
 \varphi_i(t)\gtrsim t^{8/7}\qquad(0<t\le1).
\]
\end{proof}

For a single set of paths of full \(\eta\)-measure, the displacement
bound holds simultaneously at all positive depths. Indeed, choose
a countable dense set of good times, intersect the corresponding
sets of paths of full measure, and use continuity of each path.

\begin{proposition}\label{footprint}
For almost every \(0<t\le1\) and every atom \(y\) of \(\mu_t\),
\[
 S_{t,y}\subset\overline B(y,Ct^{5/7}),\qquad
 \operatorname{diam} S_{t,y}\sim t^{5/7}.
\]
\end{proposition}
\begin{proof}
The inclusion follows from \eqref{displacement} and the definition
of \(\nu_{t,y}\). In particular \(d=\operatorname{diam}S_{t,y}\)
is at most \(2Ct^{5/7}\). Fix \(x\in S_{t,y}\). For every
\(\varepsilon>0\), the whole support lies in \(B(x,d+\varepsilon)\).
By Lemma~\ref{dyadlemma} and Proposition~\ref{upper},
\[
 ct^{8/7}\le\mu_t(\{y\})=\nu_{t,y}(S_{t,y})
 \le\mu_0(B(x,d+\varepsilon))\le C(d+\varepsilon)^{8/5}.
\]
Letting \(\varepsilon\) decrease to zero gives \(d\gtrsim t^{5/7}\).
\end{proof}

\subsection{The surface scaling law}
\begin{proof}[Proof of Theorem~\ref{thm:surface}]
Fix \(x\in\operatorname{supp}\mu_0\) and \(0<r\le1\).
We seek one branch whose entire flux comes from the disk.
The displacement bound tells us at what depth to look.
Since Lemma~\ref{dyadlemma} holds on a set of full measure,
we can choose a time in \((a r^{7/5},2a r^{7/5})\) from this set.
Taking the absolute constant \(a>0\) small enough gives
\[
 t\sim r^{7/5},\qquad t\le1,\qquad Ct^{5/7}\le r/4,
\]
where $C$ is the constant in \eqref{displacement}. Since $\mu_0(B(x,r/4))>0$, the displacement estimate gives
\[
 \mu_t(B(x,r/2))\ge\mu_0(B(x,r/4))>0.
\]
Choose an atom $y$ of $\mu_t$ in $B(x,r/2)$. Almost every path ending at $y$ satisfies
\[
 |X(0)-x|\le |X(0)-y|+|y-x|\le r/4+r/2<r.
\]
All the mass of this atom therefore comes from $B(x,r)$. Using \eqref{mass}, we conclude that
\[
 \mu_0(B(x,r))\ge\mu_t(\{y\})\gtrsim t^{8/7}\gtrsim r^{8/5}.
\]
Proposition~\ref{upper} gives the reverse inequality.

By Proposition~\ref{upper}, a cover of any set of positive measure by balls must have the sum of the $8/5$ powers of their radii bounded below by a positive constant. Thus
\[
 \dim_H\mu_0\ge8/5.
\]
Conversely, every disjoint family of balls of radius $r/2$ centered on the support satisfies
\[
 1\ge\sum_i\mu_0(B(X_i,r/2))\gtrsim\sum_i r^{8/5}.
\]
Take a maximal such family. Doubling the radii gives a cover of the support by at most $Cr^{-8/5}$ balls of radius $r$. Letting $r$ tend to zero gives
\[
 \frac85\le\dim_H\mu_0\le\dim_H(\operatorname{supp}\mu_0)\le\frac85.
\]
\end{proof}

\subsection{The number of branches and the boundary layer energy}
\begin{corollary}\label{layer}
For almost every $0<t\le1$ all branch masses are comparable to $t^{8/7}$ and their number is comparable to $t^{-8/7}$. For all sufficiently small $t>0$,
\[
 I(\mu,(0,t))\sim t^{3/7}.
\]
\end{corollary}
\begin{proof}
By \eqref{displacement}, the mass reaching any atom at $X_i(t)$ starts within distance $Ct^{5/7}$ of it. Proposition~\ref{upper} gives
\[
 \varphi_i(t)\le\mu_0(B(X_i(t),2Ct^{5/7}))\lesssim(t^{5/7})^{8/5}=t^{8/7}.
\]
Together with \eqref{mass} this proves the two-sided bound. Since the total mass is one,
\[
 1=\sum_i\varphi_i(t)\sim t^{8/7}\sum_i1.
\]
The number of atoms is thus comparable to $t^{-8/7}$, and
\[
 \sum_i\sqrt{\varphi_i(t)}\sim t^{-8/7}t^{4/7}=t^{-4/7}.
\]
For sufficiently small $t$ this yields
\[
 P(\mu,(0,t))\sim\int_0^t s^{-4/7}\,ds\sim t^{3/7}.
\]
For the action, apply \eqref{pathcost} with terminal time \(t\)
to each group ending at an atom of \(\mu_t\). The multiplicity
term is nonnegative by \eqref{mono}. Integration over each group
and summation give
\[
 E(\mu,(0,t))\le C t^{3/7}\sum_i\varphi_i(t)=C t^{3/7}
\]
for almost every \(t\). Continuity of the integrated energy gives
the bound for every sufficiently small \(t\).
\end{proof}

\subsection{The single branch in the interior}
The estimate \eqref{mass} also settles the support question in
\cite[Remark 1.2]{CGO}.
\begin{corollary}\label{compact}
There is an absolute \(T_0\) such that every minimizer of
\eqref{eq:halfspace} satisfies \(\mu_t=\delta_0\) for \(t\ge T_0\).
Every minimizer is compactly supported in the sense of \cite{CGO}.
\end{corollary}
\begin{proof}
Choose an absolute \(T_0\) so large that
\(1+C'(T_0/2)^{-4/7}<\sqrt2\). Take a good time
\(T\in(T_0/2,T_0)\) in Lemma~\ref{dyadlemma}. Then
\[
 1+C'T^{-4/7}<\sqrt2.
\]
By \eqref{mass} every atom has mass greater than $1/2$. Hence $\mu_T=\delta_y$ for some $y\in\mathbb R^2$. Keeping this atom fixed costs zero energy after $T$, so minimality gives
\[
 \mu_t=\delta_y\qquad(t\ge T).
\]
Now subtract $sy/T$ from every path on $[0,T]$ and continue at zero. The trace at zero and all atomic masses are unchanged. Since $\int x\,d\mu_0=0$, the change in the mean action is
\[
 \frac{|y|^2}T-\frac{2y}T\cdot\left(y-\int x\,d\mu_0(x)\right)=-\frac{|y|^2}T.
\]
Minimality forces $y=0$. Applying \eqref{displacement} at $T$ gives $|X(0)|\le CT^{5/7}$ almost surely. A second application at almost every $t\in(0,T)$ gives
\[
 |X(t)|\le |X(0)|+Ct^{5/7}\le2CT^{5/7}.
\]
By narrow continuity all slices are supported in a common bounded ball.
\end{proof}

Together with Lemma~\ref{dyadlemma}, Proposition~\ref{footprint}
and Corollary~\ref{layer}, this proves Theorem~\ref{thm:branching}.

\section{The exterior magnetic field}\label{exterior}

Magnetic imaging records the field above the sample. We derive
the estimates used in Section~\ref{comparison} from the surface law.
Fix a minimizer \(\mu\) of \eqref{eq:halfspace}. In the current-free
exterior the magnetic field has zero curl and zero divergence.
Its normal component is therefore harmonic. In the units of the
planar model we take the decaying Poisson extension of the trace
\(\mu_0\). At height \(z>0\) above the surface, write
\[
 P_z(w)=\frac{z}{2\pi(z^2+|w|^2)^{3/2}},\qquad
 b_z=P_z*\mu_0,\qquad F_z(x,r)=\int_{B_r(x)} b_z(w)\,dw .
\]
In particular \(b_z\ge0\) and \(\int_{\mathbb R^2}b_z=1\).
We use the symmetry of \(P_z\) and the identity
\(P_z*P_h=P_{z+h}\) \cite[Chapter III]{Stein}.

\subsection{The effect of probe height}
\begin{corollary}\label{probe}
Let \(\mu\) be as in Theorem~\ref{thm:surface}. For every
\(x\in\operatorname{supp}\mu_0\) and \(0<r,z\leq1\),
\[
 F_z(x,r)\sim
 \begin{cases}
    r^2 z^{-2/5},&0<r\leq z,\\
    r^{8/5},&z\leq r\leq1 .
 \end{cases}
\]
\end{corollary}
\begin{proof}
The upper mass bound holds for disks with arbitrary centers
by Proposition~\ref{upper}. For radii larger than one it follows
from the total mass bound. Splitting the integral into \(B_z(w)\)
and the annuli with radii \(2^jz\) gives
\[
 b_z(w)\lesssim z^{-2}z^{8/5}
     +\sum_{j\ge0}\frac{z(2^{j+1}z)^{8/5}}{(2^jz)^3}
 \lesssim z^{-2/5}.
\]
For \(w\in B_z(x)\), the contribution of \(B_z(x)\) alone is at
least \(c z^{-2}\mu_0(B_z(x))\gtrsim z^{-2/5}\). This proves the
first estimate. If \(r\ge z\), a fixed fraction of the Poisson kernel
centered at any \(y\in B_{r/2}(x)\) lies in \(B_r(x)\). This gives
the lower bound. For the upper bound, the sources in \(B_{2r}(x)\)
contribute at most \(\mu_0(B_{2r}(x))\). The remaining contribution
is bounded by
\[
 C r^2\sum_{j\ge1}\frac{z(2^{j+1}r)^{8/5}}{(2^jr)^3}
 \lesssim zr^{3/5}\le r^{8/5}.
\]

\end{proof}

\subsection{Flux correlations in a single image}
Choose two points independently with density \(b_z\).
The probability that they lie less than \(r\) apart is
\[
 C_z(r)=\iint_{|x-y|<r} b_z(x)b_z(y)\,dx\,dy.
\]
The centers in this average need not lie on the support of
\(\mu_0\), so the bounds in Corollary~\ref{probe} cannot be
integrated directly against \(b_z(x)\,dx\).

\begin{corollary}\label{corr}
For \(0<z\le1/2\) and \(0<r\le1\),
\[
 C_z(r)\sim
 \begin{cases}
 r^2z^{-2/5},&0<r\le z,\\
 r^{8/5},&z\le r\le1 .
 \end{cases}
\]
\end{corollary}
\begin{proof}
For each displacement \(h\in\mathbb R^2\), Tonelli's theorem gives
\begin{equation}\label{pair}
 \begin{aligned}
 \int_{\mathbb R^2} b_z(x)b_z(x+h)\,dx
 &=\iint P_{2z}(u+h-v)\,d\mu_0(u)\,d\mu_0(v)\\
 &=\int b_{2z}(u+h)\,d\mu_0(u).
 \end{aligned}
\end{equation}
Here the two factors of \(P_z\) convolve to give \(P_{2z}\).
Integrating over \(|h|<r\) yields
\[
                  C_z(r)=\int F_{2z}(u,r)\,d\mu_0(u).
\]
The centers now lie on the support of the trace, so
Corollary~\ref{probe} applies at height \(2z\). On the remaining
interval \(z\le r\le2z\) the ratio of \(r^2(2z)^{-2/5}\) to
\(r^{8/5}\) lies between \(2^{-2/5}\) and \(1\).
\end{proof}

\subsection{Interior and exterior energy scaling}
We first identify the boundary term. Since \(\int_0^\infty P_{2z}(w)\,dz=1/(4\pi|w|)\) for \(w\ne0\),
integrating \eqref{pair} with \(h=0\) gives
\[
 4\pi\int_0^\infty\int_{\mathbb R^2} b_z(x)^2\,dx\,dz
 =\iint\frac{d\mu_0(u)\,d\mu_0(v)}{|u-v|}.
\]
The diagonal contributes nothing because the trace has finite
energy and hence no atoms. For a layer of finite thickness the
surface mass bounds give the dependence on height.

\begin{corollary}\label{energies}
For \(0<z\le1/2\),
\[
                      \int_{\mathbb R^2}b_z(x)^2\,dx\sim z^{-2/5}.
\]
\end{corollary}
\begin{proof}
Set \(h=0\) in \eqref{pair}. The pointwise estimates in the proof
of Corollary~\ref{probe} give \(b_{2z}(u)\sim z^{-2/5}\) on
\(\operatorname{supp}\mu_0\). Hence
\[
 \int_{\mathbb R^2}b_z^2=\int b_{2z}\,d\mu_0\sim z^{-2/5}.
\]
\end{proof}

\begin{proof}[Proof of Theorem~\ref{thm:energy}]
The internal estimate is Corollary~\ref{layer}. For \(0<r\le1/2\)
Corollary~\ref{energies} gives
\[
 \int_0^r\int_{\mathbb R^2}b_z(x)^2\,dx\,dz
 \sim\int_0^r z^{-2/5}\,dz=\frac53 r^{3/5}.
\]
At depth \(t=r^{7/5}\) the two powers agree. Thus for all sufficiently
small \(r\),
\[
 I(\mu,(0,r^{7/5}))\sim
 \int_0^r\int_{\mathbb R^2}b_z(x)^2\,dx\,dz\sim r^{3/5}.
 \qedhere
\]
\end{proof}
\subsection*{Declaration of Generative AI and AI-Assisted Technologies}
During the preparation of this work, the authors used ChatGPT (OpenAI) to assist in exploring alternative formulations and proofs, reviewing mathematical arguments, and improving the presentation of the manuscript. The authors independently verified the mathematical arguments, reviewed and edited the resulting content, and take full responsibility for the final manuscript.

\end{document}